\documentclass[11pt]{article}

\usepackage[margin=1in]{geometry}
\usepackage{amsmath, amssymb, amsthm}
\usepackage{graphicx}
\graphicspath{{./figures/}}
\usepackage{xcolor}
\definecolor{OliveGreen}{cmyk}{0.64,0,0.95,0.40}
\usepackage{tcolorbox}
\usepackage{tikz}
\usepackage{blkarray}   
\usepackage{parskip}
\usepackage{hyperref}
\hypersetup{
    colorlinks,
    linkcolor={blue!50!black},
    citecolor={black},
    urlcolor={blue!80!black}
}
\newcommand{\mat}[1]{\left[ \begin{matrix}#1 \end{matrix} \right]}
\newcommand{\asy}[2][1.6]{\underset{\makebox[0pt]{\scalebox{#1}[1]{$\scriptstyle\sim$}}}{#2}}
\newcommand{\asyrank}{\asy{R}}

\newcommand{\rank}{\mathrm{rank}}
\newcommand{\ip}[1]{\langle #1 \rangle}
\newcommand{\Pf}{\mathcal{P}_{\mathrm{f}}}
\newtheorem{theorem}{Theorem}
\newtheorem{proposition}[theorem]{Proposition}
\newtheorem{corollary}[theorem]{Corollary}

\renewcommand{\flat}{\mathrm{flat}}

\theoremstyle{definition}
\newtheorem{example}{Example}
\theoremstyle{plain}
\AddToHook{env/example/begin}{\pushQED{\qed}}
\AddToHook{env/example/end}{\popQED}

\newtheorem{definition}{Definition}
\newtheorem{lemma}{Lemma}

\newcommand{\pad}{\mathrm{pad}}

\renewcommand{\Re}{\mathbb{R}}

\newcommand{\bi}{\mathbf{i}}
\newcommand{\bj}{\mathbf{j}}

\newcommand{\bm}{\mathbf{m}}
\newcommand{\bn}{\mathbf{n}}

\title{Euclidean Tensor Geometry and Diversity Theory}
\author{David Bryant, University of Otago\\[1mm]
Paul Tupper, Simon Fraser University}
\date{}

\begin{document}

\maketitle

\begin{abstract}
    On November 24th, 2026, OpenAI released {\emph{Euclidean geometry in the asymptotic spectrum of tensors}} \cite{OpenAI2026EuclideanTensorGeometry} on {\tt github.com}. The manuscript introduced concepts underpinning subsequent manuscripts claiming proofs for some of the most famous conjectures in   theoretical computer science and number theory, including the complexity of matrix multiplication, VNP $\neq$ VP, the Extended Riemann Hypothesis, the $abc$ conjecture and Schanuel's conjecture. Here we show how several of the key concepts in this theory can be simply and elegantly reformulated using {\em spectral diversities}. The connection with diversity theory was made only implicitly in the November manuscript and confirmed only afterwards. As an example, we show that the matrix multiplication exponent is given by taking the supremum over all nontrivial three-point spectral semidiversities of the sum of the distances between the three pairs of points divided by the diversity of all three points.  We review the necessary background from algebraic complexity and diversity theory, compare our reformulation with results provided by OpenAI, and suggest directions for future investigation. 
\end{abstract}

\section{Introduction}

On November 24th, 2026, OpenAI released {\emph{Euclidean geometry in the asymptotic spectrum of tensors}} \cite{OpenAI2026EuclideanTensorGeometry} on {\tt github.com}.
This manuscript describes the theoretical framework underpinning several of OpenAI's results released on the same day, including the Matrix Multiplication lower bound \cite{OpenAI2026NineFourths},
circuit complexity (VP $\neq$ VNP) \cite{OpenAI2026PathsTreesGrids,OpenAI2026HamiltonianPermanent}, and the resolution of the 
Sunflower Conjecture \cite{OpenAI2026Sunflowers}. Shortly afterwards, in December 2026, these ideas were expanded in a manuscript  {\emph{Arithmetic Tensor Geometry}} \cite{OpenAI2026ArithmeticTensorGeometry} which OpenAI identified as a theoretical framework underpinning manuscripts claiming proofs for the $abc$ conjecture \cite{OpenAI2026abc}  the Extended Riemann Hypothesis  \cite{OpenAI2026ERH} and Schanuel's conjecture \cite{OpenAI2026Schanuel}.

In the Euclidean Tensor Geometry manuscript, functions defined on finite subsets of Euclidean spaces are defined, and used as an important part of the theory \cite{OpenAI2026EuclideanTensorGeometry}. These functions turn out to be special cases of the theory of \emph{diversities}; part of a body of work we have been developing since 2012, \cite{BryantTupper12}.

While exploring the connections between diversities and the new theory we quickly realized that many of the key concepts introduced in \cite{OpenAI2026EuclideanTensorGeometry} could be reformulated using diversities in a way which is both simple and elegant, and reveals how these concepts were part of a natural and incremental progression from existing mathematics. 

The goal of this manuscript is to describe this reformulation and indicate how it corresponds to concepts presented in \cite{OpenAI2026EuclideanTensorGeometry}. We have aimed to present these ideas in a way which avoids as much specialist notation and language as possible, even if that initially reduces mathematical generality. For example, we view tensors solely as high dimensional arrays of real numbers. This doesn't remove the need for some awkward notation (particularly relating to indexing), but it does mean that we can present ideas without assuming too much background in abstract algebra and tensor theory. By doing so, we hope to illuminate what appears to be the beginnings of an elegant and powerful theory (despite its origins) to a much larger audience. 

There are other motivations for reformulating mathematical objects which go beyond clarity of exposition. The diversity-based formulation also suggests new directions where this new theory could head. We conclude the manuscript with some thoughts and speculations along these lines. 

One thing needs to be made clear from the start. The connection with diversities provides a way to reformulate the concepts and problems; it does not provide a  short-cut to solving those problems in a way that miraculously bypasses the need for the difficult and impressive toolkit of algebraic complexity. Conservation of difficulty remains, even if AI has changed the units. 

An outline of the paper is as follows:~
\begin{itemize}
    \item Section~\ref{sec:tensors} provides background on tensors and their manipulation. Following \cite{GolubVanLoan2013MatrixComputations}  we define tensors as multiple-dimensional arrays. The one difference is that we associate dimensions to elements in an arbitrary finite set, rather than just number them.  
    \item Section~\ref{sec:diversities} provides a concise introduction to diversity theory, stating some of the basic concepts and giving pointers to relevant literature.
    \item Section~\ref{sec:spectral_diversities} is the main part of the manuscript. Here we introduce the concepts of a {\em spectral system} and a {\em spectral diversity} which make up the new framework.
    \item Section~\ref{sec:matrix_multiplication} shows how the lower bound on the arithmetic complexity of matrix multiplication reduces to deciding whether a given three-point diversity is spectral.
    \item Section~\ref{sec:EuclideanTensors} indicates how the concept of {\em tensor pricing} introduced in \cite{OpenAI2026EuclideanTensorGeometry} corresponds to a special case of spectral diversities.
    \item Section~\ref{sec:future} describes open problems and speculations which follow from the connection between diversities and the new tensor theory.
\end{itemize}

{\bf A note on attribution}:

The results we describe here were first presented during a talk {\em Euclidean Tensor Geometries, Attribution Issues, and
OpenAI regurgitation of Diversity Theory} at the New Zealand Mathematical Society Colloquium, December 2nd, 2026. The connection between tensor prices and diversities was only made implicitly in \cite{OpenAI2026EuclideanTensorGeometry}.  
Given that it  used the same notation and described diversity results which were already in print, we speculate that OpenAI drew on the existing diversity literature in its preprint \cite{OpenAI2026EuclideanTensorGeometry}. On December 7th, Zhou \cite[Remark 3.8, p. 52]{Zhou2026} pointed out that  OpenAI's binary diagonal price  \cite{OpenAI2026EuclideanTensorGeometry} was a submodular diversity in the language of \cite{BryantTupper2026Submodular}. On December 10th a community-maintained revision of OpenAI's paper explicitly cited our work in a revision of the Euclidean Tensor Geometry paper \cite[pp.~3, 9, 26]{OpenAI2026EuclideanRevised}. Later OpenAI manuscripts cited the diversity literature explicitly (e.g. \cite{OpenAI2026ArithmeticTensorGeometry,OpenAI2026abc,OpenAI2026ERH}).  

We used Claude and ChatGPT to help understand and  translate the material in the OpenAI manuscripts and algebraic complexity literature. The AIs provided the first confirmation that the set functions studied in \cite{OpenAI2026EuclideanTensorGeometry} were indeed diversities, and we used them to develop and correct drafts of the concepts, proofs and text presented here. We acknowledge our debt to Jeroen Zuiddam for explaining algebraic complexity so clearly in his thesis \cite{Zuiddam2018}.

\section{Background on Tensors and Spectral Points} \label{sec:tensors}

In this section we will attempt to cover sufficient background to present and discuss OpenAI's main results, and do so in a way which assumes as little specialized mathematics as possible. To do this, we make some stylistic decisions, and for the moment sacrifice some generality. 
 
 \subsection{Tensors}

We view tensors as multiple-dimensional arrays \cite{KoldaBader2009,Lim2021}. The elements of a tensor are taken to be from a field $\mathbb{F}$, though here we will only consider the case $\mathbb{R}$. The number of dimensions of the array gives the order of the tensor. Scalars are 0-order tensors, vectors are first order tensors, matrices are second order tensors. One of the major difficulties of mathematics involving tensors is notation, particularly how to specify which dimension is which and how the tensor is shaped and reshaped. Rather than working with tensor dimensions numbered $1,2,\ldots,k$ we will follow \cite{OpenAI2026EuclideanTensorGeometry} and define a tensor on a finite set $X$ to be one with dimensions labeled (one-to-one) with elements of $X$. Note that we talk about a tensor {\em on} a set $X$ but a tensor {\em over} a field $\mathbb{F}$.

We  adapt multi-index notation \cite{GolubVanLoan2013MatrixComputations}  to pick out individual entries in the tensor. The {\em size} of a tensor on $X$ is a vector of sizes in each dimension, indexed by $X$. We assume in the following that $X$ is nonempty. 

Suppose that $\bm$ and $\bn$ are two vectors with integer entries indexed by elements of $X$, where $\bm_x, \bn_x \geq 1$ for $x \in X$. We use $[\bn]$ to denote the set 
\[[\bn] = \{\bi \in \mathbb{N}^{X}: 1 \leq \bi_x \leq \bn_x \, \forall x \in X \}\]
and let $\bm \ast \bn$ denote the vector given by
\[(\bm \ast \bn)_x = \bm_x \cdot \bn_x \quad \forall x \in X.\]

Let $S$ and $T$ be tensors on $X$ of sizes $\bm$ and $\bn$, respectively.
\begin{itemize}
    \item The {\em direct sum} of a tensor $S$ and $T$ is a tensor on $X$ of size $\bm + \bn$ with 
    \begin{align*}
        (S \oplus T)_{\bi} & = S_{\bi} & \mbox{for all $\bi \in [\bm]$}\\
        (S \oplus T)_{\bm + \bj} & = T_{\bj} & \mbox{for all $\bj \in [\bn]$}
    \end{align*}
and zero elsewhere.
    \item The {\em tensor product} of $S$ and $T$ is the tensor on $X$ with size $\bm \ast \bn$ given by 
    \[(S \otimes T)_{( \ldots, (\bi_x,\bj_x),\ldots)} = S_{(\ldots,\bi_x,\ldots)} \cdot T_{(\ldots,\bj_x,\ldots)}\]
    for all $\bi \in [\bm]$ and $\bj \in [\bn]$. Unless specified, we order pairs of indices using lexicographic ordering, so that the pair $(\bi_x,\bj_x)$ corresponds to the index $(\bi_x - 1)\bn_x + \bj_x$.
    \item We use $\ip{r}$ to denote the {\em diagonal} of size $(r,r,\ldots,r)$ given by 
    \[(\ip{r})_{\bi} = \begin{cases} 1 & \mbox{ if $\bi_x = \bi_y$ for all $x,y \in X$} \\ 0 & \mbox{ otherwise. } \end{cases}\]
    This is the tensor analogue of the identity matrix. We use the notation $\Delta_X(r)=\ip{r}$ when we wish to emphasize the set the tensor is defined on.
   \item We let $\Delta_X =\Delta_X(2)$ denote the tensor $\ip{2}$  on $X$. This is a $2 \times 2 \times \cdots \times 2$ tensor with a one in position $(1,1,\ldots,1)$, a one in position $(2,2,\ldots,2)$ and zeros elsewhere. 
   \item Let $U|V$ be a bipartition of $X$. Let $\flat_{U|V}(T)$ denote the matrix (i.e.\ second-order tensor)
   with rows indexed by $[\bn_U]$ and columns indexed by $[\bn_V]$, given by
   \[ \bigl(\flat_{U|V}(T)\bigr)_{\bi_U,\,\bi_V} = T_{\bi} \quad \mbox{for all $\bi \in [\bn]$.} \]
   Here, $\bi_U$ and $\bn_U$ denote the restrictions of $\bi$ and $\bn$ to $U$,
   and rows and columns are ordered lexicographically. By convention, if one of $U$ or $V$ is empty then  $\flat_{U|V}(T)$ is a vector. 
\end{itemize}

We next define the tensor equivalent of a matrix transformation
\[T \mapsto U T V^*.\]
Let $T$ be a tensor on $X$ of size $\bn$ and let $\bm$ be a vector of sizes indexed by $X$. For each $x \in X$, let $M^{(x)}$ be an $\bm_x \times \bn_x$ matrix. We define the {\em multilinear matrix product} \cite[\S2.2]{Lim2021}, \cite{deSilvaLim2008}
\[(\{M^{(x)}\}_{x \in X}) \cdot T = S\]
where for $\bi \in [\bm]$,
\[S_{\bi} = \sum_{\bj \in [\bn]} \left( \prod_{x \in X} M^{(x)}_{\bi_x \bj_x} \right) T_\bj.\]
$S$ is then a tensor on $X$ of size $\bm$.

For example, if $T = \Delta_X$ and for each $x \in X$ the matrix $M^{(x)}$ is $\bm_x \times 2$ then 
\[S_{\bi} =  \prod_{x \in X} M^{(x)}_{\bi_x 1}  +  \prod_{x \in X} M^{(x)}_{\bi_x 2}\]
for each $\bi \in [\bm]$.

\subsection{Tensor rank} \label{subsec:tensor_rank}

The tensor analogue of a rank one matrix is a {\em simple tensor}. A tensor $T$ on $X$ with size $\bn$ is {\em simple}  if there are vectors $\{u^{(x)} \in \Re^{\bn_x} \}_{x \in X}$ such that  for all $\bi \in [\bn]$,
\[T_{\bi} = \prod_{x \in X} u^{(x)}_{\bi_x}.\]
Simple tensors are the tensor analogues of rank one matrices. 

The {\em tensor rank $R(T)$} of a tensor on $X$ is the smallest value $r$ such that $T$ can be written as the sum of $r$ simple tensors \cite{Hitchcock1927}. Zero tensors are given rank 0: $R(0)=0$. Note that if $T$ is a matrix then the tensor rank equals the matrix rank. For all bipartitions $U|V$ of $X$, 
\[\rank(\flat_{U|V}(T)) \leq R(T),\]
see, e.g.,  \cite{Landsberg2012}.

There is an equivalent formulation of tensor rank. Let $S$ and $T$ be tensors on a finite set $X$. We write $S \preceq T$ and say that $S$ is a {\emph{restriction}} of $T$ if there are matrices $\{M^{(x)}\}_{x \in X}$ such that 
\[S = (\{M^{(x)}\}_{x \in X}) \cdot T.\]
This ordering is reflexive $(T \preceq T)$, transitive ($R\preceq S,\,S \preceq T \Rightarrow R \preceq T$) but not anti-symmetric $(S \preceq T,\, T \preceq S \not \Rightarrow S=T)$. We say that $S$ and $T$ are {\em equivalent} if $S \preceq T$ and $T \preceq S$, and write this as $S \cong T$.

An equivalent characterization of tensor rank for $T \neq 0$ is then
\begin{equation} R(T) = \min\{r: T \preceq \ip{r}\}, \label{eq:rankform}\end{equation}
see \cite[\S4.1]{Zuiddam2018} and \cite{WigdersonZuiddam2026}.

As an example, let $T= \Delta_{\{1,2,3\}}$, let $M^{(1)}=M^{(2)}=I$, and let $M^{(3)}=( 1 \ \ 1)$. 
Then 
\[
S_{\colon \colon 1} = \left( \begin{array}{cc} 1 & 0 \\ 0 & 1  \end{array} \right).
\]
We have turned a third-order diagonal tensor into a third-order tensor with a trivial third dimension using local operations, and hence $S$ is a restriction of $T$: $S \preceq T$.

Let $T^{\otimes \ell}$ denote the $\ell$-fold tensor product 
\[
  T^{\otimes \ell} = \underbrace{T \otimes T \otimes \cdots \otimes T}_{\ell \text{ times}} .
\]
Define the {\em asymptotic tensor rank} of $T$ by 
\[\asyrank(T) = \lim_{\ell \to \infty} [R(T^{\otimes \ell})]^{1/\ell}.\]
The limit exists by Fekete's lemma, since $R(S \otimes T) \leq R(S)R(T)$, and equals $\inf_\ell [R(T^{\otimes \ell})]^{1/\ell}$ \cite{Strassen1988,Zuiddam2018}.

Asymptotic rank was introduced by Strassen \cite{Strassen1988} in his work on determining the most efficient algorithm for multiplying $n \times n$ matrices. Matrix multiplication is a bilinear map taking two matrices as input and returning a matrix as output. This map can therefore be encoded as a tensor of size $(n^2,n^2,n^2)$, called the {\em multiplication tensor}. Let 
\[\omega = \inf\{\tau: \mbox{two $n\times n$ matrices can be multiplied using $O(n^\tau)$ arithmetic operations} \}.\]
Strassen \cite[(1.3)]{Strassen1988} showed that if $T$ is the $n\times n$ matrix multiplication tensor then 
\[\asyrank(T) = n^\omega.\]
See \cite{Strassen1973}, \cite[Ch.~15]{BCS1997} and \cite[\S4.1]{Zuiddam2018} for details and further background.

\subsection{Spectral points} \label{subsec:spectral_point}

Computing the rank and asymptotic rank of a tensor is notoriously difficult, even for small tensors. Strassen introduced spectral points as a tool for bounding and approximating tensor rank and subrank \cite{Strassen1986,Strassen1988,Strassen1991}; see \cite{Zuiddam2018,WigdersonZuiddam2026} for surveys.

A {\em spectral point} for the set of tensors on a finite set $X$ is a real-valued function $\phi$ satisfying
\begin{align}
S \preceq T \, &\Rightarrow \phi(S) \leq \phi(T) \label{eq:spectral_mono} \\
\phi(S \otimes T) &= \phi(S) \cdot \phi(T) \label{eq:spectral_prod}\\
\phi(S \oplus T) &= \phi(S) + \phi(T) \label{eq:spectral_plus}\\
\phi( \Delta_X ) &= 2 \label{eq:spectral_normalisation}
\end{align}
for all tensors $S,T$ on $X$ with $|X|\geq 2$, (see, e.g. \cite{Zuiddam2018}). These conditions imply that $\phi(T) \geq 0$ for all $T$ and that $\phi(T) > 0$ implies $\phi(T) \geq 1$. Note that since any nonzero tensor satisfies $\langle 1 \rangle \preceq T $, $\phi(T) \geq 1$ for nonzero tensors $T$.

Furthermore, $R(T) = r$ implies 
\[\phi(T) \leq \phi(\ip{r}) = r\]
and
\[\phi(T) = [\phi(T^{\otimes \ell})]^{1/\ell} \leq [R(T^{\otimes \ell})]^{1/\ell}\]
for all $\ell$, giving 
\[\phi(T) \leq \asyrank(T).\]
Strassen \cite{Strassen1988} (see also \cite[\S2.8]{Zuiddam2018}) showed that this bound is tight, in the sense that for each tensor $A$ on $X$ there is a spectral point $\phi$ such that $\phi(A) = \asyrank(A)$.

\section{An introduction to diversities} \label{sec:diversities}

Diversities are an extension of the concept of a metric space, so it makes sense to start our introduction there.  A metric space $(X,d)$ is a pair consisting of a set $X$ and a non-negative real-valued function $d$
(a metric) defined on pairs of points satisfying, for all $x,y,z \in X$
\begin{quotation}
\noindent (M1) $d(x,y) = 0$ if and only if $x=y$,\\
(M2) $d(x,y)=d(y,x)$,\\
(M3) $d(x,z) \leq d(x,y)+ d(y,z)$.
\end{quotation}
Often (M1) is relaxed to 
\begin{quotation}
\noindent (M1') $d(x,y) = 0$ if $x=y$. 
\end{quotation}
In this case we refer to $(X,d)$ as a semimetric space and $d$ as a semimetric. 

Diversities are a way of extending the definition of a metric space to allow the function to be defined on all finite subsets of $X$. Let $\Pf(X)$ denote the family of finite subsets of $X$. A diversity \cite{BryantTupper12} is a pair $(X,\delta)$ where $X$ is a set and $\delta$ is a non-negative real-valued function defined on finite subsets of $X$ such that for all $A,B,C \in \Pf(X)$
\begin{quotation}
\noindent (D1) $\delta(A)=0$ if and only if $|A|\leq 1$,\\
(D2) $\delta(A \cup C) \leq \delta(A \cup B) + \delta(B \cup C)$ whenever $B \neq \emptyset$.
\end{quotation}
The name `diversity' comes from `phylogenetic diversity' \cite{Faith1992PD}. Often we will relax $(D1)$ to 
\begin{quotation}
(D1') $\delta(A)= 0$ if $|A|=1$.
\end{quotation}
In this case we refer to $(X,\delta)$ as a semidiversity. 

Note that we always have $\delta(\emptyset)=0$. Rather  than stating this for every example, just assume we have already done so.

Two important properties of diversities are {\emph{monotonicity}} and {\em subadditivity on intersecting sets}: 
\begin{quotation}
\noindent (D3) $\delta(A) \leq \delta(B)$ if $A \subseteq B$;\\
(D4) $\delta(A \cup B) \leq \delta(A) + \delta(B)$ whenever $A \cap B \neq \emptyset$.
\end{quotation}
Indeed, you can show that (D1), (D3), (D4) is an equivalent set of axioms for diversities.

If we start with a diversity $(X,\delta)$ and then define $d(x,y)=\delta(\{x,y\})$ for all $x,y \in X$, then $(X,d)$ is a metric space we call the {\em induced metric}. Likewise, if you start with a metric space $(X,d)$ and define $\delta(A)$ to be the diameter of the set $A$, then $(X,\delta)$ is a diversity. A second example is the {\em Steiner diversity}: for any finite set of points $A$ in a metric space, let $\mathcal{T}(A)$ consist of all trees $(V,E)$ with $A \subseteq V \subseteq X$. We define the Steiner diversity $\delta_{\mathrm{St}}$ of $A$ to be the infimum of the total lengths of trees with nodes in $X$ connecting $A$:
\[
\delta_{\mathrm{St}}(A) = \inf_{(V,E) \in \mathcal{T}(A)} \sum_{(u,v) \in E} d(u,v).
\]
Though in general there is an infinite family of diversities with a given induced metric, these diversities are always sandwiched between the diameter and the Steiner diversity for the metric \cite[Theorems~3--4]{BryantTupper14}:
\[
\mbox{diam} (A) \leq \delta(A) \leq \delta_{\mathrm{St}} (A).
\]
We also immediately have $\delta_{\mathrm{St}}(A) \leq (|A|-1) \mbox{diam}(A)$.

As an example, consider the unit square in $\Re^2$ with the Euclidean metric. Any diversity that has the Euclidean metric as its induced metric must give values at least the diameter and at most the Steiner diversity. For this particular metric space those values can be quite far apart. There are subsets of $\Re^2$ that have arbitrarily large $\delta_{\mathrm{St}} (A)$ for any fixed non-zero diameter, but the ratio between these values is never greater than $|A|-1$, and $\delta(A)$ is always sandwiched between them. \\

At this point, a natural question would be how, or whether, such a natural and general concept could be genuinely new. To the best of our knowledge, diversity axioms were first published by us in 2012 in \cite{BryantTupper12}, but there were some tantalizingly similar definitions not too long before \cite{Balk2009,Vitanyi2011,Wolpert2004}. Oddly, none of these definitions assumed or implied monotonicity---adding more points could potentially decrease the function; see for example \cite[Ex. 2.5]{dovgoshey2015extended}. 
This property is absolutely central to all of diversity theory.

    There are many  motivating examples of diversities that arise in multiple areas of mathematics. The length of the shortest tour through a set of points is a diversity \cite{BryantTupper14}.  If the metric space is geodesic, circumradius (infimum of radii of  balls enclosing the points) is a diversity \cite{bryant2023diversities}. If you consider sets of strings of equal length, the function that counts the number of locations where the strings do not all agree is also a diversity. Another example is the minimum length of an enclosing zonotope of a finite set of points in $\Re^k$ \cite{Guibas2003,bryant2024linear}.

An especially rich variety of diversities can be defined on $X = \Re^k$. An important class is the $\ell_1$-diversities: for finite $A \subseteq \Re^k$ let
\[
\delta(A) = \sum_{i=1}^k \max_{a,b\in A} a_i -b_i.
\]
The induced metric of an $\ell_1$ diversity is an $\ell_1$ metric. The theory of $\ell_1$ diversities introduced in \cite{BryantTupper14} is the natural analogue to the $\ell_1$ theory of vector spaces and leads to direct generalizations of famous and useful embedding results. This thread led to the best polynomial time approximation algorithms for certain classes of \textsc{Hypergraph Sparsest Cut} \cite{JozefiakShepherd2023}. For finite connected hypergraphs with positively weighted hyperedges, the role of the shortest path metric is played here by the {\em Hypergraph Steiner} diversity, equal to the minimum weight  sub-hypergraph which connects a subset of vertices. The Hypergraph Steiner diversity is the maximal diversity $\delta$ such that for each hyperedge $A$, $\delta(A)$ is bounded above by the weight of $A$ \cite[Theorem~3]{BryantTupper14}. \\

It appears that the natural diversity analogue for Euclidean distance is mean-width. The mean width of a set in $\Re^k$ is defined as the normalized average width of the convex hull of the set in direction $u$, averaged over all possible directions $u$:
\[
\delta_w(A) = \frac{1}{\omega_k} \int_{u \in \mathbb{S}^{k-1}} \left( \max_{a \in A} a^T u - \min_{a \in A} a^T u \right) \, d\nu(u)
\]
where $\mathbb{S}^{k-1}$ is the unit sphere in $\Re^k$ and $\nu$ is the uniform probability measure on it. We select $\omega_k = \int_{u \in \mathbb{S}^{k-1}} |u_1| \, d\nu(u)$ so that the induced metric of $\delta_w$ is the Euclidean metric.  Mean width has had a long career in the field of convex geometry. In \cite{BryantTupper14} we showed that mean width is a diversity on the finite subsets of $\Re^k$. But even more is true: let $X$ be any finite subset of $\Re^k$, and let $\delta$ be mean width restricted to subsets of $X$. Then $(X,\delta)$ is $\ell_1$-embeddable \cite[Propositions~7 and~9]{BryantTupper14}. It is not an $\ell_1$-diversity on $\Re^k$ itself for $k \geq 2$. The dimension of the $\ell_1$-space required to embed $(X,\delta)$ into depends on the number of points of $X$. (We can actually embed $(\Re^k,\delta_w)$ itself into an $L_1$-space, but we don't want to have to do the measure theory required for that here.)

Mean width has another property that turns out to be important for tensor geometry: it is Minkowski linear \cite{Schneider14}. A (Minkowski) linear diversity $(\Re^k,\delta)$ is one where
\[
\delta(A +B )  = \delta(A) + \delta(B) , \ \ \ \ \delta(\lambda A) = \lambda \delta(A), \ \ \lambda> 0,
\]
for all nonempty finite $A,B \subset \Re^k$.
A diversity $(\Re^k,\delta)$ is  (Minkowski) sublinear if 
\[
\delta(A +B )  \leq \delta(A) + \delta(B) , \ \ \ \ \delta(\lambda A) = \lambda \delta(A), \ \ \lambda> 0,
\]
for all nonempty finite $A,B \subset \Re^k$.
In  \cite{bryant2023diversities,bryant2024linear} we develop a fairly complete theory of linear and sublinear diversities, with a range of algebraic and geometric characterizations. The (generalized) circumradius plays a central role, as do connections with Choquet theory and valuations. 

Recently we have investigated diversities (on a finite set) which are intersecting submodular \cite{BryantTupper2026Submodular}, showing that these can be embedded into a sublinear diversity, thereby providing apparently novel geometric representations for some of the most widely studied objects in combinatorial optimization. Quite remarkably, every sublinear diversity on $\Re^k$ which is intersecting submodular is also linear \cite{BryantTupper2026Submodular}.

\section{Spectral Diversities} \label{sec:spectral_diversities}

Much of the work on spectral points has focused on tensors of a fixed order, for example, tensors with some fixed dimension $k$. The overall goal of this section is to explore spectral points which are defined on some set $X$, but which induce, in a sense, spectral points on subsets of $X$. This approach leads to a geometric viewpoint of spectral points. 

The key tool is provided by Botero et al.~\cite[Lemmas~4.10--4.11]{BoteroEtAl2026} who showed, for some large classes of spectral points, how a spectral point on $X$ might induce spectral points on subsets $A$ of $X$. 

The key idea is {\em padding}. Think of a vector in $\Re^n$. We can think of that tensor as an $n \times 1$ matrix, or an $n \times 1 \times 1$ three-dimensional tensor, or an $n \times 1 \times \cdots \times 1$ tensor of arbitrary dimension. We are not changing the entries of the tensor, just the way we think about its dimension.

In the same way, suppose that $T$ is a tensor on $A$. We can convert that into tensor on $X$ by simply asserting that the array is of length $1$ in all the dimensions corresponding to $X \setminus A$. The entries of the tensor haven't changed. We write this new tensor as $\pad_X(T)$.  We make use of the following properties of padding.

\begin{proposition} \label{prop:padding_properties}
    Suppose that $\emptyset \neq A \subseteq X$ and let $S,T$ be tensors on $A$. 
    \begin{align}
    S \preceq T &\Rightarrow \pad_X(S) \preceq \pad_X(T), \label{eq:pad_mono} \\
    S \preceq (S \oplus T), \label{eq:pad_proj} \\
\pad_X(S \otimes T) & = \pad_X(S) \otimes \pad_X(T), \label{eq:pad_prod}\\
\pad_X(S \oplus T) & \preceq \pad_X(S) \oplus \pad_X(T). \label{eq:pad_sum}
    \end{align}
\end{proposition}
\begin{proof} 
Suppose that $\left(\{M^{(a)}\}_{a \in A}\right) \cdot T = S$. For each $x \in X \setminus A$ let $M^{(x)}$ be the $1 \times 1$ matrix $\mat{1}$. Then $\left(\{M^{(x)}\}_{x \in X}\right) \cdot \pad_X(T) = \pad_X(S)$.

For identity~\eqref{eq:pad_proj}, project each factor of $S \oplus T$ onto its first block to recover $S$.

    Identity~\eqref{eq:pad_prod} follows from the definition of the tensor product, since for all dimensions in $X \setminus A$ both $\pad_X(S)$ and $\pad_X(T)$ have size one, $1 \cdot 1=1$, and the corresponding entries agree.

   For $x \in A$ let $U^{(x)}$ be the identity matrix and for $x \in X \setminus A$ let $U^{(x)} = \mat{1 & 1}$. Then $(\{ U^{(x)}\}_{x \in X}) \cdot (\pad_X(S) \oplus \pad_X(T))  = \pad_X(S \oplus T)$ and \eqref{eq:pad_sum} follows.
\end{proof}

We might try to obtain a spectral point $\phi_A$ on $A \subset X$ from a spectral point on $\phi$ on $X$ by letting
$\phi_A(S) = \phi(\pad_X S)$. But in general this  violates the definition of a spectral point in two ways: we may have $\log_2(\phi_A(\Delta_A))\neq 1$ and $\phi_A(S \oplus T)\neq \phi_A(S) + \phi_A(T)$. 

Botero et al.~\cite{BoteroEtAl2026} explore a family of functionals $F_\theta$ that are parameterized by distributions on the set of bipartitions of the (finite) set $X$ of dimensions. For our purposes here, we will regard real tensors as complex tensors. Lemma~4.10 of \cite{BoteroEtAl2026} shows that the functionals $F_\theta$ satisfy 
\begin{equation}
 \log_2 F_{\theta} (\pad_X(T)) =  C_A \log_2 F_{\theta'} (T)   \label{eq:BoteroPadding}
\end{equation} 
for all nonzero tensors $T$ on $A \subseteq X$ when $C_A >0$, where $C_A$ is the total $\theta$-weight of bipartitions splitting $A$. Here $\theta'$ is the distribution obtained by  restricting those bipartitions to $A$, adding the weights of identical restrictions  and dividing by $C_A$.  Note that $C_A = 0$ if none of the bipartitions in the support of $\theta$ have both sides intersecting $A$. In this case $F_\theta(\pad_X(T))=1$ for nonzero $T$.

The family $F_\theta$ of functionals already includes, as a special case, a large set of spectral points: those corresponding to distributions $\theta$ which give positive weight only to bipartitions which separate only one element from the rest \cite[Corollary~3.31]{CVZ2023} (see also \cite[Corollary~2.20]{BoteroEtAl2026}).

If we are to use an analogy with \eqref{eq:BoteroPadding} to construct a system of spectral points on overlapping sets we need to work with their logs.

\begin{definition} \label{def:spectral_system}
    A {\em spectral system} on a set $X$ is a set of functionals $\{\phi_A\}_{A \in \Pf(X)}$ and nonnegative constants $\{\delta(A)\}_{A \in \Pf(X)}$, with $\delta(A) = 0$ whenever $|A| \leq 1$, such that:
\begin{enumerate}
\item For all finite $A \subseteq X$ with $\delta(A)>0$, $\phi_A$ is a spectral point for tensors on  $A$. If $\delta(A)=0$, $\phi_A(T)=1$ for nonzero tensors $T$ on $A$ and $\phi_A(0)=0$.
\item For every finite $A,B$ such that $\emptyset \neq A \subseteq B \subseteq X$, and every non-zero tensor $T$ on $A$
\begin{equation} \delta(A) \log_2 \phi_A(T)  = \delta(B) \log_2   \phi_B(\pad_B(T)). \label{eq:spec_system_inclusion} \end{equation}
\end{enumerate}
\end{definition}

\begin{example} \label{ex:gauge}
    Let $U|V$ be a partition of a set $X$. For each finite $A \subseteq X$ let $\delta(A) = 1$ if $A$ intersects both $U$ and $V$, and $\delta(A) = 0$ otherwise. Define $\phi_A(T) = \rank(\flat_{U \cap A|V \cap A}(T))$. Then $\phi_A$ is a spectral point whenever $\delta(A) > 0$ \cite{Strassen1988,CVZ2023,VranaZuiddam2026}.

Suppose that $\emptyset \neq A \subseteq B \subseteq X$, for $B$ finite. If $\delta(A) > 0$ then $A$ intersects both $U$ and $V$. Let $T$ be a nonzero tensor on $A$ of size $\bn$. 

Let $\bm$ denote the size of tensor $\pad_B(T)$. Then $\bm_x = \bn_x$ for all $x \in A$ and $\bm_x = 1$ for all $x \in  B \setminus A$. Furthermore, for all $\bi \in [\bm]$ we have $(\pad_B(T))_\bi  = T_{\bi_A}$, where $\bi_A$ is the restriction of $\bi$ to elements in $A$. We claim that $\flat_{U \cap A| V \cap A}(T)$ and $\flat_{U \cap B|V \cap B}(\pad_B(T))$ are the same matrix up to row and column permutations. Hence
\begin{align*}
\delta(A) \log_2 \phi_A(T)  & = \log_2 \rank(\flat_{U \cap A|V \cap A}(T)) \\
& = \log_2 \rank(\flat_{U \cap B|V \cap B}(\pad_B(T))) \\ 
& = \delta(B) \log_2 (\phi_B(\pad_B(T))).
\end{align*}

If $\delta(A)=0$, then $A$ is contained in either $U$ or $V$. Then 
\[
\phi_B(\pad_B(T)) = \rank(\flat_{U \cap B|V \cap B}(\pad_B(T))) =1
\]
and so $\log_2(\phi_B(\pad_B(T)))=0$. Hence the equality \eqref{eq:spec_system_inclusion} holds. 

So $\{\phi_A \}_{A \in \Pf(X)}$ and $\{\delta(A)\}_{A \in \Pf(X)}$ form a spectral system on $X$.
\end{example}

Theorem~\ref{thm:spectral_is_diversity} below justifies the choice of  notation $\delta$  in Definition~\ref{def:spectral_system}.

\begin{lemma} \label{lem:spectral_div}
Let $\phi$ be a spectral point on the finite set $X$ and suppose
\begin{equation} \label{eq:spectral_diversity_vals}
\delta(A) = \log_2 \phi(\pad_X(\Delta_A))
\end{equation}
for all finite nonempty $A \subseteq X$, with $\delta(A)=0$ for all $A$ such that $|A| \leq 1$. Then $(X,\delta)$ is a semidiversity.
\end{lemma}
\begin{proof}
Define $T_Y = \pad_X \Delta_Y$ for all nonempty  $Y \subseteq X$. Let $\bn^{(Y)}$ denote the size of $T_Y$, so 
\[(\bn^{(Y)})_x = \begin{cases} 2 & x \in Y \\
1 & x \in X \setminus Y. \end{cases} \]

Suppose that $\emptyset \neq A \subseteq B \subseteq X$. Let $U^{(x)} = \mat{1 & 0 \\ 0 & 1}$ for all $x \in A$,   $U^{(x)} = \mat{1,1}$ for all $x \in B \setminus A$ and $U^{(x)} = \mat{1}$ for all $x \in X \setminus B$. Then 
\[ (\{U^{(x)}\}_{x \in X}) T_B  = T_A\]
so $T_A \preceq T_B$. 

Now let $A$ and $B$ be two intersecting subsets of $X$. Define 
\[U^{(x)} = \mat{1&0&0&0\\0&0&0&1} \qquad U^{(y)} = \mat{1&0\\0&1} \qquad U^{(z)} = \mat{1}\]
for all $x \in A \cap B$, $y \in (A \cup B) \setminus (A \cap B)$ and $z \in X 
\setminus (A \cup B)$. Then 
\[T_{A \cup B} = \left(\{U^{(x)}\}_{x \in X} \right) \cdot (T_A \otimes T_B)\]
so $T_{A \cup B} \preceq T_A \otimes   T_B$ and
\begin{align*}
    \delta(A \cup B) & = \log_2 \phi(T_{A \cup B}) \\
    & \leq \log_2 \phi(T_A \otimes T_B) \\
    & = \log_2 \phi(T_A) + \log_2 \phi(T_B) \\
    & = \delta(A) + \delta(B).
\end{align*}
\end{proof}

\begin{theorem} \label{thm:spectral_is_diversity}
    Let $X$ be a set (possibly infinite) and suppose that $\{\phi_A\}_{A \in \Pf(X)}$ and constants $\{\delta(A)\}_{A \in \Pf(X)}$ make up a spectral system on $X$. Then $(X,\delta)$ is a semidiversity.
\end{theorem}
\begin{proof}
Let $Y$ be a finite nonempty subset of $X$. For any nonempty subset $A$ of $Y$, \eqref{eq:spec_system_inclusion} applied to $T=\Delta_A$ implies
\[
\delta(A) = \delta(Y) \log_2 \phi_Y (\pad_Y \Delta_A).
\]
If $\delta(Y)=0$, this gives $\delta(A)=0$ for all $A \subseteq Y$. Otherwise, by
Lemma~\ref{lem:spectral_div}, the restriction of $\delta$ to subsets of $Y$ is a multiple of a semidiversity, and is therefore a semidiversity. Therefore $(X,\delta)$ is a semidiversity.
\end{proof}

We can now formally define spectral diversities.

\begin{definition}
    A (semi)diversity $(X,\delta)$  is a {\em spectral (semi)diversity} if there are functionals $\{\phi_A\}_{A \in \Pf(X)}$ such that $\{\phi_A\}_{A \in \Pf(X)}$ and  $\{\delta(A)\}_{A \in \Pf(X)}$ form a spectral system.
\end{definition}

Note that the zero semidiversity on any nonempty set is spectral, because in Definition~\ref{def:spectral_system} we can take $\phi_A(T)=1$ for all nonzero tensors $T$ on $A$,
Furthermore, if $(X,\delta)$ is a spectral (semi)diversity, then  so is $(X,c \delta)$ for all $c > 0$. 
   
 \begin{example} (Example~\ref{ex:gauge} continued)
     For each bipartition $U|V$ of $X$, the semidiversity $(X,\delta_{U|V})$ given by 
     \[\delta_{U|V}(A) = \begin{cases} 1 & \mbox{ $A$ intersects $U$ and $V$} \\ 0 & \mbox{ otherwise.} \end{cases}\]
     is a spectral semidiversity. 
 \end{example}   

For the remainder of this section we prove a remarkable result: when $X$ is finite, $\phi_X
$ is a spectral point, and $(X,\delta)$ is determined by \eqref{eq:spectral_diversity_vals} then the functionals determined by \eqref{eq:spec_system_inclusion} form a spectral system. Hence spectral systems with $\delta(X)>0$ (on finite $X$) are (up to scaling) in one-to-one correspondence with spectral points. This characterization first appeared in \cite[Sect.~2.2]{OpenAI2026EuclideanTensorGeometry}, see also \cite[Lemma 2.32]{Zhou2026}. Note that different spectral systems can yield the same spectral diversity \cite[p. 79]{Zhou2026}

\begin{theorem} \label{thm:spec_systems_exist}
    Let $X$ be a finite set, let $\phi_X$ be a spectral point on $X$ and suppose for all non-empty $A \subseteq X$ that
    \[\delta(A) = \delta(X) \log_2 \phi_X(\pad_X(\Delta_A))\]
    with $\delta(X)>0$ and $\delta(\emptyset)=0$.
For each $A \subseteq X$ such that $\delta(A)>0$ define $\phi_A$ by
\[  \phi_A(T)  =  \left(\phi_X(\pad_X(T))\right)^{\delta(X)/\delta(A)}.\]
When $\delta(A) = 0$, let $\phi_A(T)=1$ for all nonzero tensors $T$ on $A$ and $\phi_A(0)=0$. Then $\{\phi_A\}_{A \subseteq X}$  and $\{\delta(A)\}_{A \subseteq X}$ form a spectral system.
\end{theorem}
\begin{proof}
By Lemma~\ref{lem:spectral_div} and scale invariance, $(X,\delta)$ is  a semidiversity.

We show that for all $A \subseteq X$ such that $\delta(A) > 0$, the functional
\[  \phi_A(T)  =  \big(\phi_X(\pad_X(T))\big)^{\delta(X)/\delta(A)}\]
satisfies \eqref{eq:spectral_mono}---\eqref{eq:spectral_normalisation}. 


If $S \preceq T$ then $\pad_X(S) \preceq \pad_X(T)$ by Proposition~\ref{prop:padding_properties}, \eqref{eq:pad_mono}, so $\phi_X(\pad_X(S)) \leq \phi_X(\pad_X(T))$ and
\[\phi_A(S) = \big(\phi_X(\pad_X(S))\big)^{\delta(X)/\delta(A)} \leq \big(\phi_X(\pad_X(T))\big)^{\delta(X)/\delta(A)} = \phi_A(T), \]
giving \eqref{eq:spectral_mono}.

Property~\eqref{eq:spectral_prod} follows directly from \eqref{eq:pad_prod} and \eqref{eq:spectral_prod} applied to $\phi_X$. For normalization \eqref{eq:spectral_normalisation} we note 
\[
\phi_A(\Delta_A) = \bigl(\phi_X(\pad_X(\Delta_A))\bigr)^{\delta(X)/\delta(A)} = \bigl(2^{\delta(A)/\delta(X)}\bigr)^{\delta(X)/\delta(A)} = 2.
\]
We also have $\phi_A(\langle r \rangle ) = r$ for all positive integers $r$. This follows from normalization, monotonicity, and multiplicativity, since for all $m \geq 1$
\[
2^{\lfloor m \log_2 r \rfloor} \leq \phi_A(\langle r\rangle)^m \leq 2^{\lceil m \log_2 r \rceil}.
\]
Taking $m$th roots and letting $m \rightarrow \infty$ gives the result.

It remains to show that $\phi_A(S \oplus T) = \phi_A(S) + \phi_A(T)$ for all tensors $S$ and $T$ on $A$. This step is more difficult since, in general,
\[\pad_X(S \oplus T)  \neq \pad_X(S) \oplus \pad_X(T).\]

Recall that two tensors $U$ and $V$ are equivalent, written $U \cong V$, if we have $U \preceq V$ and $V \preceq U$.

Up to equivalence, tensors on a set form a {\em commutative semiring} \cite[Sect.~4.2.1]{Zuiddam2018}. Furthermore, for any tensor $T$,
\[\underbrace{T \oplus T \oplus \cdots \oplus T}_{r \text{ times}} \cong T \otimes \ip{r}.\]
We thus have a tensor version of the binomial theorem 
\begin{align*}
    (S \oplus T)^{\otimes 2} &\cong S^{\otimes 2} \,\oplus \, (S \! \otimes \! T) \!\otimes \!\ip{2} \, \oplus \, T^{\otimes 2} \\
    (S \oplus T)^{\otimes 3} &\cong S^{\otimes 3} \,\oplus \, (S^{\otimes 2} \! \otimes \! T) \!\otimes \!\ip{3} \, \oplus \, 
    (S \! \otimes \! T^{\otimes 2}) \!\otimes \!\ip{3} \, \oplus \,T^{\otimes 3} 
\end{align*}
and more generally,
\begin{align*}
    (S \oplus T)^{\otimes n} & \cong \bigoplus_{j=0}^{n}  S^{\otimes j} \otimes T^{\otimes (n-j)} \otimes \ip{\tbinom{n}{j}}.
\end{align*}
Here $U^{\otimes 0}=\langle 1 \rangle$.

We first show that $\phi_A(S \oplus T) \geq \phi_A(S) + \phi_A(T)$. Suppose that $n \geq 1$. For each $k=0,\ldots,n$ we have by Proposition~\ref{prop:padding_properties}, \eqref{eq:pad_proj} that
\[S^{\otimes k} \otimes T^{\otimes (n-k)} \otimes \ip{\tbinom{n}{k}} \,\, \preceq \,\, \bigoplus_{j=0}^{n}  S^{\otimes j} \otimes T^{\otimes (n-j)} \otimes \ip{\tbinom{n}{j}}.\]

Hence
\[
\phi_A(S \oplus T)^n = \phi_A( (S \oplus T)^{\otimes n}) \geq \binom{n}{k} \phi_A(S)^k \phi_A(T)^{n-k}.
\]
Summing over $k$ gives 
\[
(n+1)\phi_A(S \oplus T)^n \geq (\phi_A(S) + \phi_A(T) )^{n}.
\]
Taking $n$th roots and letting $n \rightarrow \infty$ gives $\phi_A(S \oplus T) \geq \phi_A(S) + \phi_A(T)$.

We now show $\phi_A(S \oplus T) \leq \phi_A(S) + \phi_A(T)$. By Proposition~\ref{prop:padding_properties}, \eqref{eq:pad_sum}, 
\[\pad_X \left(\bigoplus_{j=0}^{n}  S^{\otimes j} \otimes T^{\otimes (n-j)} \otimes \ip{\tbinom{n}{j}} \right) \preceq 
\bigoplus_{j=0}^{n} \pad_X \left( S^{\otimes j} \otimes T^{\otimes (n-j)} \otimes \ip{\tbinom{n}{j}} \right)\] 
and $\phi_X$ satisfies \eqref{eq:spectral_plus}, so 
\begin{align*}
  \phi_A(S \oplus T)^{n\delta(A)/\delta(X)}
  & = \phi_X\left(\pad_X(S \oplus T)\right)^n \\
  & = \phi_X\left(\pad_X\left((S \oplus T)^{\otimes n}\right)\right) \\
  & = \phi_X\left(\pad_X\left(\bigoplus_{j=0}^{n} S^{\otimes j} \otimes T^{\otimes (n-j)} \otimes \ip{\tbinom{n}{j}}\right)\right) \\
  & \leq \sum_{j=0}^{n} \phi_X\left(\pad_X\left(S^{\otimes j} \otimes T^{\otimes (n-j)} \otimes \ip{\tbinom{n}{j}}\right)\right) \\
  & = \sum_{j=0}^{n} \phi_A\left(S^{\otimes j} \otimes T^{\otimes (n-j)} \otimes \ip{\tbinom{n}{j}}\right)^{\frac{\delta(A)}{\delta(X)}} \\
  & = \sum_{j=0}^{n} \left(\tbinom{n}{j}\, \phi_A(S)^j\, \phi_A(T)^{n-j}\right)^{\frac{\delta(A)}{\delta(X)}} \\
  & \leq \sum_{j=0}^{n} \left(\phi_A(S) + \phi_A(T)\right)^{\frac{n\delta(A)}{\delta(X)}} \\
  & = (n+1)\left(\phi_A(S) + \phi_A(T)\right)^{\frac{n\delta(A)}{\delta(X)}}.
\end{align*}
Taking both sides to the power of $\delta(X)/(n\delta(A))$ and letting 
$n \rightarrow \infty$
we obtain $\phi_A(S \oplus T) \leq \phi_A(S) + \phi_A(T)$.

It remains to show \eqref{eq:spec_system_inclusion}. First take $B = X$. Suppose that $\emptyset \neq A \subseteq X$ and that $T$
 is a nonzero tensor on $A$. If $\delta(A) >0$ the result follows by construction. For the $\delta(A)=0$ case see \cite[Lemma~2.32]{Zhou2026}. For the more general case of $\emptyset \neq A \subseteq B \subseteq X$, apply the special case to $T$ on $A$ and $\pad_B T$ on $B$, and use $\pad_X(T) = \pad_X( \pad_B (T))$.
 \end{proof}

The following gives an alternative definition of a spectral diversity. 

\begin{corollary} \label{cor:alt_definition}
A finite (semi)diversity $(X,\delta)$ with $|X|\geq 2$ is spectral if and only if there is a spectral point $\phi$ on $X$ such that
\[
\delta(A) = \delta(X) \log_2 \phi(\pad_X \Delta_A)
\]
for $\emptyset \neq A \subseteq X$.
An infinite (semi)diversity is spectral if and only if each of its finite restrictions is spectral.
\end{corollary}
\begin{proof}
If $\delta(X)=0$, then $\delta(A)=0$, for all $A \subseteq X$, and so any spectral point on $X$ gives the result. So assume $\delta(X)>0$.
For the first forward implication, apply \eqref{eq:spec_system_inclusion} to $T = \Delta_A$ with $B= X$. The reverse implication is Theorem~\ref{thm:spec_systems_exist}.

For the infinite case, one direction follows from the fact that the restriction of a spectral system to any finite subset is still a spectral system. For the other direction, suppose every finite restriction is spectral. For each finite $A$ with $\delta(A)>0$, let $K_A$ be the set of all spectral points on $A$ with the topology of pointwise convergence. It is nonempty and compact, since the conditions defining a spectral point define a closed subset of the compact set 
\[
\prod_{T \neq 0} [1, R(T)].
\]

In the compact product of the $K_A$, each \eqref{eq:spec_system_inclusion} defines a closed subset. Any collection of finitely many of the equations holds for a spectral system on the finite union of the sets involved. The
finite intersection property shows the existence of a single compatible family on $X$.
\end{proof}

\section{Spectral diversities and the matrix multiplication lower bound} \label{sec:matrix_multiplication}

Here we show how the asymptotic lower bound problem for matrix multiplication can be formulated using spectral diversities. 
We show that the matrix multiplication exponent is given by taking the supremum over all nonzero three-point spectral semidiversities of the sum of the pair values divided by the triple value.
For another treatment, see \cite[Lemma 4.17]{Zhou2026}.

\begin{theorem}
Let $X=\{1,2,3\}$. Then 
\[
\omega = \sup_{\delta}  \frac{\delta(\{1,2\}) + \delta(\{2,3\}) + \delta(\{1,3\})}{\delta(\{1,2,3\})}.
\]
where the supremum is taken over all nonzero spectral semidiversities $(X,\delta)$.
\end{theorem}

\begin{proof}
For distinct $i,j \in X$, let $T_{ij}=\pad_X \Delta_{\{i,j\}}$. Let $T= T_{12} \otimes T_{23} \otimes T_{13}$. Up to local permutations
$T$ is the $2 \times 2$ multiplication tensor \cite[\S5.1]{Blaser2013} and $2^\omega = \asyrank(T)$ by the results described in Section~\ref{subsec:tensor_rank}.

Suppose that $(X,\delta)$ is a nonzero spectral semidiversity, and let $\phi_X$ be a spectral point on $X$ such that 
\[
\delta(A) = \delta(X) \log_2 \phi_X(\pad_X \Delta_A)
\]
for all $\emptyset \neq A \subset X$, which exists by Corollary~\ref{cor:alt_definition}.
For distinct $i, j \in X$ we get $\delta(\{i,j\}) = \delta(X) \log_2 \phi_X(T_{ij}) $.

Multiplicativity gives $\phi_X(T) = \phi_X(T_{12}) \phi_X(T_{23}) \phi_X(T_{13})$ and so 
\[
\frac{\delta(\{1,2\}) + \delta(\{2,3\}) + \delta(\{1,3\})}{\delta(X)} = \log_2 \phi_X(T) \leq \log_2 \asyrank(T)  = \omega.
\]

On the other hand, by Strassen's result in Subsection~\ref{subsec:spectral_point} there is a spectral point $\phi_X$ on $X$ such that $\phi_X(T) = \asyrank(T)$. Let $\delta(A) = \log_2 \phi_X(\pad_X \Delta_A)$ for $\emptyset \neq A \subseteq X$. Then $(X,\delta)$ is a spectral semidiversity, with $\delta(X)=1$, for which the ratio is $\omega$.
\end{proof}

The principal accomplishment of \cite{OpenAI2026NineFourths} is to establish the existence of a spectral point $\phi_X$ on $X=\{1,2,3\}$ for which $\log_2 \phi_X(T) = 9/4$, or in our language, a spectral diversity on $X$ such that the ratio $9/4$ is attained. We note that in their example $\delta(X)=1$ and $\delta(\{i,j\})=3/4$ for distinct $i,j \in X$.

\section{Spectral diversities and Euclidean prices} \label{sec:EuclideanTensors}

Theorem~1.1 of \cite{OpenAI2026EuclideanTensorGeometry} both defines and asserts the existence of {\em Euclidean prices}. We reproduce the theorem in full, and then  translate the concepts into the language of spectral diversities. Here $W(S)$ is the mean-width of a set $S \subseteq K$ and $\Delta_S(q)$ denotes the tensor $\ip{q}$ with dimensions (parties) assigned to  points in $S$.

\begin{theorem}[Euclidean prices {\cite[Theorem 1.1]{OpenAI2026EuclideanTensorGeometry}}]
Let $\Bbbk$ be a field and $K$ a real Hilbert space. There is a compatible assignment $H(T;x)$
to every tensor $T$ over $\Bbbk$ and every placement $x$ of its indices in $K$ such that
\begin{enumerate}
  \item $H(\Delta_S(q)) = W(S) \log_2 q$ for every nonempty finite $S \subset K$ and integer
  $q \ge 1$, where $W$ is mean width; in particular a binary wire between $u$ and $v$ has
  price $\|u-v\|$;
  \item for each finite $S \subset K$ of positive diameter there is a spectral point $F_S$ with
  $H(T;x) = W(S)\log_2 F_S(T)$ for every tensor placed in $S$ (indices grouped at each site,
  one-dimensional factors at unused sites), and enlarging $S$ leaves $H(T;x)$ unchanged;
  \item for each nonzero $T$, $H(T;x)$ depends on $x$ only through the distances
  $\|x_i - x_j\|$, and $H(T;tx) = t\,H(T;x)$ for $t \ge 0$.
\end{enumerate}
\end{theorem}

First note that this theorem works more generally than the presentation here. For simplicity suppose that $\Bbbk =  \Re$ and $X = K = \Re^n$.  In the following assume $|S|\geq 2$.

\begin{itemize}
\item  A placement $x = (x_1,\ldots,x_r)$ of an $r$-tensor $T$ is an assignment of points of $X$ to each party (dimension) of $T$. In \cite{OpenAI2026EuclideanTensorGeometry} the placement is allowed to include repeated points. Also, when the manuscript speaks of a tensor `placed in $S$' there is no guarantee that every element of $S$ is assigned to a dimension of $T$. 
\item Write $\delta(S)=W(S)$ and  $\phi_S = F_S$ for all finite $S \subseteq X$. 
\item In item 2 of the Theorem, pre-processing is carried out on the tensor before it is passed to the spectral point $F_S$. 
Grouping indices at each site converts $T$ into (in our terminology) a tensor on some subset $A \subseteq S$. 
Adjoining one-dimensional factors corresponds to padding $\pad_S$. Hence item 2 corresponds to the assertion that  each nonempty subset $A \subseteq S$ and each nonzero tensor $T$ on $A$ we have 
that $H$ evaluates to $\delta(S) \log_2 \phi_S(\pad_S(T))$.
\item Item 1 corresponds to the assertion that applying $H$ to $\Delta_S(q)$ gives $\delta(S) \log_2 q$. This is actually just a consequence of item 2 and the functionals $F_S$ being spectral points. 
\item Item 3, restricted to binary diagonals, corresponds to the fact that mean-width $W(S)$ depends only on the distances between points in $S$ and $W(tS) = t W(S)$.
\end{itemize}

With these translations, we have that the statement of Theorem~1.1 of \cite{OpenAI2026EuclideanTensorGeometry} asserts that the mean-width diversity is a spectral diversity.

\section{Some future directions} \label{sec:future}

We conclude with an informal discussion of aspects of diversity theory which could potentially inform future development of this theory. 

\begin{enumerate}
\item Proposition~5.2 of \cite{OpenAI2026EuclideanTensorGeometry} implies that every spectral diversity is intersecting submodular. We have not found a direct proof of this result --- it requires a more extensive algebraic complexity toolkit than what was used in the proof of Theorem~\ref{thm:spectral_is_diversity}. We say that a diversity is {\em submodular} if it is intersecting submodular (only the zero semidiversity is fully submodular), and establish a number of geometric embedding properties of these diversities in  \cite{BryantTupper2026Submodular}.
\item So far, all tensors considered have finite dimensions. It may be possible to relax this, and consider tensors with uncountably many dimensions. At this point, it would be useful to observe that for sublinear diversities on finite dimensional spaces (including mean width), $\sup\{\delta(A):A \in \Pf(B)\}$ is finite for all compact sets $B$, and also that these diversities satisfy Hausdorff continuity properties \cite{bryant2023diversities,bryant2024linear}. 
\item A further feature of mean width is that if we take any linear transform used in the Johnson-Lindenstrauss lemma we obtain an equivalent approximation for mean width. That is, mean width for $n$ points in high dimensions can be closely approximated by mean width for points in $O(\log n)$ dimensional space. There is a rich literature on the effect of random projections on mean width and other valuations (see, e.g. \cite{Schneider14}).
\item CAT(0) spaces are a special class of geodesic metric spaces that include both Euclidean spaces and trees \cite{BridsonHaefliger1999}.  \cite{OpenAI2026EuclideanTensorGeometry} shows that the induced metrics of spectral diversities are necessarily embeddable in CAT(0) spaces. However, \cite{Korten2026} gives an example of CAT(0) space that is not the induced metric space of any spectral diversity. It remains to provide a necessary and sufficient condition for a diversity to be spectral.
\end{enumerate}

\bibliographystyle{plain}
\bibliography{EuclideanTensorPaper}       

\end{document}